\documentclass[11pt,reqno]{amsart}
\usepackage{graphicx, fullpage,bbm, subfigure}
\usepackage{amssymb, amsmath, amsthm,tikz, bm,bbm}
\usepackage{epstopdf,enumitem,esint}
\usepackage{verbatim,mathabx}
\usepackage{xcolor,mathrsfs,mathtools,stmaryrd,microtype}
\usepackage[T1]{fontenc}
\usepackage[utf8]{inputenc}
\usepackage{hyperref}
\newcommand{\be}{\begin{equation} }
\newcommand{\ee}{\end{equation}}
\newcommand{\bse}{\begin{subequations}}
\newcommand{\ese}{\end{subequations}}

\newcommand{\mr}{\mathbb{R}}

\newcommand{\p}{\partial}

\theoremstyle{plain}
\newtheorem{theorem}{Theorem}[section]

\newtheorem{lemma}{Lemma}[section]

\newtheorem{definition}{Definition}[section]
\theoremstyle{definition}
\newtheorem{remark}{Remark}[section]
\allowdisplaybreaks[4]
\theoremstyle{definition}

\numberwithin{equation}{section}

\title[Spectral Analysis of Periodic Traveling Waves in a Fifth-Order KdV-Type Equation with a Free Parameter]{Spectral Analysis of Periodic Traveling Waves in a Fifth-Order KdV-Type Equation with a Free Parameter}

\author[L. Fan]{Lili Fan*}%
\address[Lili Fan]{ School of Mathematics and Statistics,
Henan Normal University, Xinxiang 453007, China}
\email{fanlily89@126.com, fanlili@htu.edu.cn (corresponding author)}
\author[J. Yang]{Jiahao Yang}
\address[Jiahao Yang]{ School of Mathematics and Statistics,
Henan Normal University, Xinxiang 453007, China}
\email{yangjh01x@163.com}
\author[C. Fan]{Chenxiao Fan}
\address[Chenxiao Fan]{School of Mathematics and Statistics,
Henan Normal University, Xinxiang 453007, China}
\email{fanchxyz@163.com}

\date{}

\begin{document}

\begin{abstract}
This paper investigates the spectral stability of small-amplitude periodic traveling wave solutions to a fifth-order KdV-type equation with a free nonlinear parameter~$b$, which embraces several integrable systems including the Lax, Kaup-Kupershmidt, and Sawada-Kotera equations. Using a Lyapunov-Schmidt reduction, we construct a family of $2\pi/k$-periodic traveling waves and derive their explicit asymptotic expansions. The spectral stability of these waves is then analyzed via Floquet-Bloch theory and perturbation methods, reducing the problem to the study of a $3\times 3$ matrix eigenvalue problem near the origin in the spectral plane. Analyzing the associated discriminant, we obtain a modulational instability criterion depending only on the nonlinear parameter~$b$. In particular, we show that instability occurs when $4b^2-27b-6>0$, while stability holds for $4b^2-27b-6<0$. Our results align well with the known stability of three integrable cases and provide a complete characterization for non-integrable parameter values.
\end{abstract}
\thispagestyle{empty}
\maketitle

\setcounter{tocdepth}{1}
%\tableofcontents


%\vskip 0.2cm


\section{Introduction}
 Water wave models have long served as fundamental tools for understanding various nonlinear dispersive phenomena in fluid mechanics, oceanography, and related physical systems. These models describe the dynamics of wave propagation and capture the interplay between nonlinearity and dispersion, which is crucial for wave formation, stability, and evolution. Among them, the classical Korteweg-de Vries (KdV) equation \cite{BENJAMIN}
\begin{equation} \label{eq:KdV}
u_t + u_{xxx} + u u_x = 0, \qquad (x,t)\in \mathbb{R}^2,
\end{equation}
is one of the most fundamental models for unidirectional long-wave propagation with weak nonlinearity and dispersion. Originally derived by Korteweg and de Vries in 1895 in the study of shallow water waves \cite{BENJAMIN}, the KdV equation has subsequently found extensive applications in plasma physics, nonlinear optics, lattice dynamics, and other fields. The KdV equation has attracted considerable attention not only because of its remarkable physical relevance, but also due to its profound mathematical structure--complete integrability. However, the KdV equation is valid only under the asymptotic balance that the amplitude parameter $\varepsilon$ and the dispersion parameter $\delta$ (the ratio of water depth to wavelength) satisfy $\varepsilon \sim \delta^2 \ll 1$ \cite{Co}. When the wave amplitude increases, the wavelength shortens, or when physical effects such as surface tension, bottom topography, or background shear flow become non-negligible, the KdV approximation breaks down and higher-order corrections are required.

Recently, a family of fifth-order KdV-type (KdV5) equations with a free parameter $b\in\mr$ has been derived within the Hamiltonian framework for surface and internal waves in stratified fluids with shear currents and Coriolis forces:
\begin{equation}\label{1.1}
u_t + u_{xxxxx} + 2(6b+1)u_x u_{xx} + 4(b+1)u u_{xxx} + 20bu^2 u_x = 0,
\quad (x,t)\in \mathbb{R}^2,
\end{equation}
as detailed in the works of Ivanov \cite{Ivanov} and Henry et al. \cite{Henry}. This equation encompasses, in a unified form, three well-known integrable systems. For $b=3/2$, it reduces to the Lax equation \cite{Wazwaz}. For $b=4$, it reduces to the Kaup-Kupershmidt (KK) equation \cite{Kaup}. For $b=1/4$, it reduces to the Sawada-Kotera (SK) equation \cite{Sawada}, which is also known as the Caudrey-Dodd-Gibbon equation \cite{Caudrey}, (see also one of the early works \cite{Satsuma}). To the best of our knowledge, the SK, KK, and Lax equations are the only completely integrable models in the given form. A celebrated feature of integrable equations is their soliton solutions, which are stable solitary waves that interact elastically and recover their original profiles after collision. Soliton solutions for integrable equations can be obtained explicitly by various methods, such as the inverse scattering method \cite{Novikov, Kaup, Satsuma, Ablowitz}.

In addition to solitary waves, periodic traveling waves form another fundamental class of solutions to nonlinear dispersive equations. Periodic traveling waves are spatially periodic solutions that retain a fixed shape while traveling at a constant speed. They are ubiquitous in nature, with prominent examples including ocean swells, plasma wave trains, and continuous-wave backgrounds in optical fibres. The investigation of such waves provides a natural setting for analyzing wave modulation and stability, and understanding their spectral properties under small perturbations is essential for identifying the mechanisms that lead to either the persistence or breakdown of these coherent structures.

The stability of periodic traveling wave solutions for the KdV-type equations has received considerable attention. For the classical KdV equation \eqref{eq:KdV}, the spectrum of the linear stability problem for cnoidal waves was completely determined in \cite{Bottman} using the connection between squared eigenfunctions and the Lax pair. For the generalized KdV (gKdV) equation with nonlinearity $f(u)$ ($f\in C^2(\mr)$), the modulational instability was investigated in \cite{Bronski,Johnson1,Johnson} via Whitham modulation theory, Evans function techniques, and Bloch-expansion methods combined with spectral perturbation analysis. An index theorem for the gKdV equation was also established in \cite{Bronski1}. Modulational stability, as well as spectral stability, has been studied for many nonlinear dispersive models, including the Whitham equation \cite{HUR}, the generalized KdV equation \cite{Bronski,MASPERO}, the general Benjamin-Bona-Mahony (BBM) and regularized Boussinesq-type equations \cite{HARAGUS,HUR1},  the $b$-family equation \cite{Fan}, the Novikov equation \cite{2024Novikov} and the fully dispersive Camassa-Holm equation \cite{HUR2}.

However, a study of periodic traveling wave solutions and their modulational stability, as well as spectral stability, for equation \eqref{1.1} has not yet been fully addressed. In the present paper, we investigate the existence, parametrization, and modulational stability of periodic traveling wave solutions to this equation, which is characterized by a fifth-order dispersion term, a cubic nonlinear term, the nonlinear dispersive term $uu_{xxx}$, and a free nonlinear parameter $b$. Our main tools are Bloch-Floquet theory and spectral perturbation methods, which reduce the spectral problem for the linearized operator with periodic coefficients to a parametrized matrix eigenvalue problem, thereby facilitating a rigorous analysis of the spectral bifurcation structure under long-wavelength perturbations. Our main result is as follows.
\begin{theorem}[Modulational Instability vs. Spectral Stability]\label{the1}
For any $k>0$ and $b\neq-1$, the sufficiently small \( 2\pi/k \)-periodic traveling wave solution of the KdV5 equation \eqref{1.1} constructed in Lemma \ref{le1} is spectrally unstable, or more precisely modulationally unstable, if $4b^2-27b-6>0$, and spectrally stable for $4b^2-27b-6<0$.
\end{theorem}

In the context of modulational instability, there typically exists a critical wave number $k^*$, for which periodic traveling waves of period $2\pi/k$ are modulationally stable when $k \in (0,k^*)$ and modulationally unstable when $k >k^*$. While the KdV equation cannot predict the modulational instability for small-amplitude periodic traveling waves \cite{Johnson1}, and the same is true for other nonlinear dispersive models, such as the Camassa-Holm and Degasperis-Procesi equations \cite{Fan}. This does suggest that such instability requires higher-order dispersive or nonlinear effects. Our conclusions for the KdV5 equation--which features both higher-order dispersion and nonlinearity--corroborate this observation. For this equation, modulational instability is triggered by the nonlinear parameter $b$, rather than the wave number $k$. Analyzing the spectral stability criterion from Theorem \ref{the1}, we find that the three well-known integrable equations--SK, KK, and Lax--are spectrally stable. These findings are consistent with the spectral stability established for their solitary waves in the limit $k\rightarrow 0$ (see \cite{WZ0}, \cite{WZ} and \cite{Pe}, respectively).

The remainder of this paper is organized as follows. In Section \ref{sec expression}, by means of the implicit function theorem and Lyapunov-Schmidt reduction, we establish the existence of a one-parameter family of small-amplitude periodic traveling waves for the local $b$-family model \eqref{1.1}, and provide a parametrized representation of these waves in terms of the wave number $k$ and the amplitude parameter $a$. In Section \ref{sec_spectral}, we carry out our main stability analysis. In Section~\ref{sec Bloch}, we linearize \eqref{1.1} about the periodic traveling waves, formulate the spectral stability problem, and perform the Bloch wave decomposition. The spectrum of the unperturbed operator is investigated in Section \ref{sec unper}. Finally, in Section~\ref{sec spectra}, through a perturbation argument and by locating the spectrum of the operator obtained from the Bloch decomposition, we derive a modulational instability criterion that depends only on the nonlinear parameter $b$.

\subsection{Notations}
Throughout this paper, we will use the following notations. The space $L^2(\mathbb{R})$ denotes the set of real or complex-valued, Lebesgue measurable functions over $\mathbb{R}$ such that
\[
\|f\|_{L^2(\mathbb{R})}=\left(\int_{\mathbb{R}}|f(x)|^2 \mathrm{~d} x\right)^{1 / 2}<+\infty,
\]
and $L^2(\mathbb{T})$ denotes the space of $2 \pi$-periodic, measurable, real or complex-valued functions over $\mathbb{R}$ such that
\[
\| f \|_{L^2(\mathbb{T})}=\left(\frac{1}{2 \pi} \int_{-\pi}^{\pi}|f(x)|^2 \mathrm{~d} x\right)^{1 / 2}<+\infty
\]
and $\|f\|_{L^{\infty}(\mathbb{T})}:=\operatorname{ess} \sup _{-\pi<z \leq \pi}|f(z)|<\infty$. Let $H^1(\mathbb{T})$ consist of $L^2(\mathbb{T})$ functions whose derivative is in $L^2(\mathbb{T})$. Let $H^{\infty}(\mathbb{T})=\bigcap_{k=0}^{\infty} H^k(\mathbb{T})$.
For $f \in L^1(\mathbb{T})$, the Fourier series of $f$ is defined by
$$
\sum_{n \in \mathbb{Z}} \widehat{f}_n \mathrm{e}^{\mathrm{i} n z}, \quad \text { where } \widehat{f}_n=\frac{1}{2 \pi} \int_{-\pi}^\pi f(z) \mathrm{e}^{-\mathrm{i} n z} \mathrm{~d} z .
$$
If $f \in L^2(\mathbb{T})$, then its Fourier series converges to $f$ pointwise almost everywhere. We define the $L^2(\mathbb{T})$-inner product as
\begin{equation}\label{1.2}
\langle f, g\rangle=\frac{1}{2 \pi} \int_{-\pi}^{\pi} f(z) \bar{g}(z) \mathrm{d} z=\sum_{n \in \mathbb{Z}} \widehat{f}_n \overline{\widehat{g}}_n.
\end{equation}
Moreover, the commutator of two operators acting on a Hilbert space is defined by the following
$$
[F, G]:=F \circ G-G \circ F.
$$

\section{Asymptotically small-amplitude periodic traveling waves}\label{sec expression}
The KdV5 equation \eqref{1.1} admits traveling wave solutions of the form $u(x, t) = u(x - ct)$,
where $c>0$ is the speed of propagation, and $u$ obeys the ODE
\[
-cu^{\prime}+u^{\prime \prime \prime \prime \prime}+4(b+1)u u^{\prime \prime \prime}+2(6b+1)u^{\prime} u^{\prime \prime}+20b u^2 u^{\prime}=0.
\]
Upon integrating once, we obtain the fourth-order ODE
\begin{equation}\label{2.11}
-cu+u^{\prime \prime \prime \prime}+4(b+1)u u^{\prime \prime}+\left(4b-1\right)\left(u^{\prime}\right)^2+\frac{20}{3}b u^3=-mc^2,
\end{equation}
where $m$ $\in\mr$ is an integration constant. Because this equation lacks both scaling and Galilean invariance, it is not permissible to simply set $c=1$, $m=0$. For a given wave number $k>0$, suppose $u$ is a $2 \pi / k$-periodic function in its argument. Then, by letting $z=k x$ and defining $\eta(z):=u(x)$, we obtain a $2 \pi$-periodic function $\eta$ in $z$ that satisfies
\begin{equation}\label{2.21}
-c\eta+k^4\eta_{zzzz}+4(b+1)k^2\eta \eta_{zz}+\left(4b-1\right)k^2\left(\eta_{z}\right)^2+\frac{20}{3}b \eta^3=-mc^2.
\end{equation}
Let $F: H^4(\mathbb{T}) \times\mr^{+}\times\mr^{+}\times\mr\rightarrow L^2(\mathbb{T})$ be defined as
\begin{equation}\label{2.31}
F(\eta ; k, c, m)=-c\eta+k^4\eta_{zzzz}+4(b+1)k^2\eta \eta_{zz}+\left(4b-1\right)k^2\left(\eta_{z}\right)^2+\frac{20}{3}b \eta^3+mc^2.
\end{equation}
Our aim is to find a non-constant $2\pi$-periodic solution $\eta \in H^4(\mathbb{T})$ of
\begin{equation}\label{2.41}
F(\eta ; k, c, m) = 0.
\end{equation}
Observing that \eqref{2.31} is invariant under the transformations $z\mapsto z+z_0$, $z\mapsto-z$ for any $z_0\in\mr$, we can take  $\eta$ to be even. The functional $F$ is clearly analytic in its arguments. Consequently for any $k>0$, $c > 0$, $m\in\mr$ and $|m|$  small enough,
\begin{equation}\label{2.51}
\eta_0(c, m)=mc+O\left(m^2\right)
\end{equation}
provides a constant solution to \eqref{2.31}-\eqref{2.41}. According to the implicit function theorem, if non-constant solutions of \eqref{2.41} bifurcate from $\eta = \eta_0$ for some $c = c_0$, then it is necessary that
\begin{equation*}
L_0 := \partial_\eta F\left(\eta_0 ; k, c_0, m\right) = -c_0 + k^4 \partial_z^4 + 4(b+1)k^2 \eta_0 \partial_z^2 + 20b \eta_0^2: \quad H^4(\mathbb{T}) \rightarrow L^2(\mathbb{T})
\end{equation*}
is not an isomorphism. A direct computation shows that $L_0 e^{iz}=0$, if and only if
\begin{equation}\label{2.61}
c_0=20b \eta_0^2+k^4-4(b+1)k^2\eta_0.
\end{equation}
For $|m|$ sufficiently small, \eqref{2.51} and \eqref{2.61} become, respectively,
\begin{equation}\label{2.71}
\eta_0 = k^4 m + O\left(m^2\right),
\end{equation}
and
\begin{equation} \label{2.81}
c_0 = k^4 - 4(b+1)k^6 m + O\left(m^2\right).
\end{equation}
Applying a Lyapunov-Schmidt procedure, one can prove the existence of a one-parameter family of non-constant, even, smooth solutions to \eqref{2.21}  in a neighbourhood of $\eta=\eta_0(k, m)$ and $c=c_0(k, m)$. The reasoning is elementary and parallels that in \cite{HUR1,HUR2}, consequently it is not repeated here. The conclusions of this analysis are presented below.
\begin{lemma}\label{le1}
For each $k > 0$, $m\in\mr$ and $|m|$ sufficiently small, there exists a family of small amplitude $2\pi/k$-periodic traveling waves of \eqref{1.1} %and, abusing notation
\begin{equation}\label{2.911}
\eta(k, a, m) := u\left(k\left(x-c(k, a, m) t\right)\right)
\end{equation}
for $|a|$ sufficiently small; $\eta$ and $c$ depend analytically on $k$ and $a$,
$\eta$ is smooth, even and $2\pi$-periodic in $z$, and $c$ is even in $a$. Furthermore, as $a \to 0$,
\begin{align}
\eta(z; k, a, m)= &\ \eta_0(k,m)+ a \cos z+a^2 \left(-\frac{5}{2k^2}+\frac{8b+3}{30k^2} \cos 2z\right)+O\left(a(a+m)^2\right), \label{2.101} \\
c(k, a, m) = &\ c_0(k,m) + \frac{-8b^2+174b+132}{15}a^2+O\left(a(a+m)^2 \right), \label{2.111}
\end{align}
with $c_0$, $\eta_0$ given in \eqref{2.71} and \eqref{2.81} respectively.
\end{lemma}
\begin{proof}The small-amplitude expansion of \eqref{2.21} is described as follows. For any fixed $k>0$, the solutions $\big(\eta(k,a,m)(\cdot), c(k,a,m)\big)$ are analytic in $a$ for $|a|\ll1$ and therefore admit the expansion
\begin{equation}\label{2.91}
\left\{
\begin{aligned}
&\eta(z; k, a, m)=\eta_0(k,m)+ a \cos z+a^2\eta_2(z; k, m)+a^3\eta_3(z; k, m)+O\left(a^2(a+m)^2\right),\\
&c(k, a, m)=c_0(k,m)+c_2(k,m)a^2 +O\left(a^2(a+m)^2\right).
\end{aligned}
\right.
\end{equation}
Substituting $\eta$ and $c$ from \eqref{2.91} into \eqref{2.21}, and expanding in terms of the order of $a$, we obtain
\begin{equation*}
\begin{aligned}
& \hspace{2em} a^0:\: -c_0\eta_0 + \frac{20}{3}b \eta_0^3 + m c_0^2 = 0, \\
& \hspace{2em} a^1:\: \partial_\eta F(\eta_0; k, c_0, m)\cos z = -c_0\cos z + k^4\cos z - 4(b+1)k^2\eta_0\cos z + 20b \eta_0^2\cos z = 0.
\end{aligned}
\end{equation*}
This holds up to terms of order $m$. To proceed,
\begin{equation*}
a^2:\: \partial_\eta F(\eta_0; k, c_0, m)\eta_2 = c_2\eta_0 +4(b+1)k^2\cos^2 z -(4b-1)k^2\sin^2 z - 20b\eta_0\cos^2 z - 2mc_0c_2. \end{equation*}
%In the subsequent discussions, the attention is restricted to \( |a| \) sufficiently small, \( m = 0 \), and the calculation of the spectrum of the corresponding linearized operator is performed up to the order of \( a \). For this purpose, it is required that solutions be calculated explicitly only up to terms of orders \( a^2 \) and \( a m\). Hence,
We assume $m = 0$, and hence $\eta_0=0$; consequently, we can solve for the required quantities that
$\eta_2=-\frac{5}{2k^2}+\frac{8b+3}{30k^2} \cos 2z$. This gives \eqref{2.101}. Finally,
\begin{equation*}
\begin{aligned}
 a^3:\: \partial_\eta F(\eta_0; k, c_0, m)\eta_3
     &= c_2\cos z - (4b+4)k^2(\cos z\,\eta_{2zz} - \eta_2\cos z) \\
     &+ (8b-2)k^2\eta_{2z}\sin z - \frac{20}{3}b\cos^3 z - 40b\eta_0\eta_2\cos z.
 \end{aligned}
\end{equation*}
Using the Fredholm Alternative, we obtain $c_2=\frac{-8b^2+174b+132}{15}$, which yields \eqref{2.111}. This
completes the proof.
\end{proof}

In what follows, we set the constant $m = 0$, and take the constant solution $\eta_0 = 0$ with $c_0=k^4$.
\section{Spectral Analysis}\label{sec_spectral}
This section is devoted to the stability of the small-amplitude $2 \pi$-periodic traveling wave solution $\eta(z ; k, a)$ of \eqref{1.1} with speed $c=c(k, a)$, whose existence for $k>0$ and $|a| \ll 1$ is guaranteed by Lemma \ref{le1}.
\subsection{Spectral stability and Bloch-wave decomposition}\label{sec Bloch}
Linearizing the KdV5 equation \eqref{1.1} about $\eta$ and introducing perturbations of the form $\eta+\varepsilon v(t,z)$ lead to
\begin{equation*}%\label{3.1}
v_t=k\p_z \left(c-k^4\p_z^4-20b\eta^2-4(b+1)k^2\p_z^2\eta+10k^2\eta_z \p_z\right)v.
\end{equation*}
For $v(z, t)=\mathrm{e}^{\lambda kt} V(z)$, $\lambda\in\mathbb{C}$, we have
\begin{equation}\label{3.11}
\lambda V=\p_z\left(c-k^4\p_z^4-20b\eta^2-4(b+1)k^2\p_z^2\eta+10k^2\eta_z \p_z\right) V=:\mathcal{T}(k,a) V.
\end{equation}
The dependence of the operator in \eqref{3.11} on the parameter $a$ arises from the dependence of $\eta$ and $c$ on $a$, as established in Lemma \ref{le1}.
\begin{definition}[Spectral stability]
For a $2 \pi / k$-periodic traveling wave solution $u(x, t)=\eta(k(x-c t))$ of \eqref{1.1},
where $\eta$ and $c$ are as in \eqref{2.101} and \eqref{2.111} respectively, we say that the periodic wave $\eta$ is spectrally unstable if the $L^2(\mathbb{R})$-spectrum of the operator $\mathcal{T}(k,a)$ intersects
the open, right half plane of $\mathbb{C}$. Otherwise, $\eta$ is deemed to be spectrally stable.
\end{definition}
%\begin{remark}\label{rem4.1}
%Since $\eta$ is an even function, the spectrum of $\mathcal{T}(k,a)$  is symmetric about both the real and imaginary axes. Consequently $\eta$ is spectrally unstable if and only if the $L^2(\mathbb{R})$-spectrum of $\mathcal{T}(k,a)$ is not contained in the imaginary axis.
%\end{remark}
Owing to the periodicity of the coefficients of $\mathcal{T}(k,a)$, Floquet theory guarantees that any solution of \eqref{3.11} in $L^2(\mathbb{R})$ takes the form $V(z)=\mathrm{e}^{i\mu z} \tilde{V}(z)$ with $\mu \in\left(-\frac{1}{2}, \frac{1}{2}\right]$ being the Floquet exponent and $\tilde{V}$  a $2 \pi$-periodic function; see \cite{HARAGUS} for a comparable treatment. Thus, the study of the spectrum of $\mathcal{T}(k,a)$ on $L^2(\mathbb{R})$ is replaced by the study of the spectrum of a family of Bloch operators on $L^2(\mathbb{T})$ parameterized by the Floquet exponent $\mu$. The precise reformulation is stated in the following lemma.
\begin{lemma}\label{lem3.2}
Consider the operator $\mathcal{T}(k,a)$ in \eqref{3.11} acting in $L^2(\mathbb{R})$, and the Bloch operators
\begin{equation}\label{T_mu}
\begin{aligned}
\mathcal{T}&(k,a,\mu)\\
&=\left(\partial_z+i \mu\right) \left(c-k^4\left(\partial_z+i \mu\right)^4-20b\eta^2-4(b+1)k^2\left(\partial_z+i \mu\right)^2\eta+10k^2\eta_z\left(\partial_z+i \mu\right)\right)
\end{aligned}
\end{equation}
acting in $L^2(\mathbb{T})$ with domain $H^5(\mathbb{T})$. Then
$$
\sigma\left(\mathcal{T}(k,a)\right)=\bigcup_{\mu \in\left(-\frac{1}{2}, \frac{1}{2}\right]} \sigma\left(\mathcal{T}(k,a,\mu)\right),
$$
here $\sigma(\mathcal{T})$ stands for the spectrum of the operator $\mathcal{T}$.
\end{lemma}

We next state the symmetry property of the operator $\mathcal{T}(k,a,\mu)$, which will be used later.
\begin{lemma}[Symmetry property]\label{leb3.2}
Assume that $\mu \in\left(-\frac{1}{2}, \frac{1}{2}\right]$. Then the spectrum of $\mathcal{T}(k,a,\mu)$ is symmetric with respect to the imaginary axis and $\sigma\left(\mathcal{T}(k,a,\mu)\right)=\sigma\left(-\mathcal{T}(k,a,-\mu)\right).$
\end{lemma}
\begin{proof}
First we take $\mathcal{S}$ to denote the reflection about the imaginary axis, defined by
\[
\mathcal{S}\psi(z)=\overline{\psi(-z)}.
\]
Set $\tilde{z}:=-z$ and notice that $\mathcal{T}(k,a,\mu)$ anti-commutes with $\mathcal{S}$
\[
\begin{aligned}
\bigl(\mathcal{T}&(k,a,\mu)\mathcal{S}\psi\bigr)(z)\\
&=\overline{\bigl(\partial_z-i\mu\bigr)
\Bigl(c-k^4(\partial_z-i\mu)^4-20b\eta^2-4(b+1)k^2(\partial_z-i\mu)^2\eta+10k^2\eta_z(\partial_z-i\mu)\Bigr)\psi(-z)}\\[4pt]
&=-\overline{\bigl(\partial_{\tilde{z}}+i\mu\bigr)
\Bigl(c-k^4(\partial_{\tilde{z}}+i\mu)^4-20b\eta^2-4(b+1)k^2(\partial_{\tilde{z}}+i\mu)^2\eta+10k^2\eta_{\tilde{z}}(\partial_{\tilde{z}}+i\mu)\Bigr)\psi(\tilde{z})}\\[4pt]
&=-\bigl(\mathcal{S}\,\mathcal{T}(k,a,\mu)\psi\bigr)(z),
\end{aligned}
\]
where we have used that $\eta$ is an even function. Assume $\lambda$ is an eigenvalue of $\mathcal{T}(k,a,\mu)$ with eigenvector $\varphi$ such as
\[
\mathcal{T}(k,a,\mu)\varphi=\lambda\varphi.
\]
Then
\[
\mathcal{T}(k,a,\mu)\mathcal{S}\varphi=-\mathcal{S}\mathcal{T}(k,a,\mu)\varphi=-\overline{\lambda}\mathcal{S}\varphi.
\]
Consequently, $-\overline{\lambda}$ also belongs to the spectrum of $\mathcal{T}(k,a,\mu)$. This demonstrates that the spectrum of $\mathcal{T}(k,a,\mu)$  is symmetric about the imaginary axis.

To proceed, we consider the reflection $\mathcal{R}$ defined by
\[
\mathcal{R}\psi(z)=\psi(-z).
\]
Then we have
\[
\begin{aligned}
\bigl(\mathcal{T}&(k,a,\mu)\mathcal{R}\bigr)\psi(z)\\
&=\bigl(\partial_z+i\mu\bigr)
\Bigl(c-k^4(\partial_z+i\mu)^4-20b\eta^2-4(b+1)k^2(\partial_z+i\mu)^2\eta+10k^2\eta_z(\partial_z+i\mu)\Bigr)\psi(-z)\\
&=-\bigl(\partial_{\tilde{z}}-i\mu\bigr)
\Bigl(c-k^4(\partial_{\tilde{z}}-i\mu)^4-20b\eta^2-4(b+1)k^2(\partial_{\tilde{z}}-i\mu)^2\eta+10k^2\eta_{\tilde{z}}(\partial_{\tilde{z}}-i\mu)\Bigr)\psi(\tilde{z})\\
&=-\bigl(\mathcal{R}\,\mathcal{T}(k,a,-\mu)\psi\bigr)(z).
\end{aligned}
\]
This yields the second property.
\end{proof}
The above lemma indicates that it is sufficient to restrict $\mu \in \left[0, \frac{1}{2}\right]$. With $k$ fixed, we denote $\mathcal{T}_{\mu, a}=\mathcal{T}(k, a,\mu)$ in the sequel.

%Note that depending upon the values of $\mu$, we may distinguish three different regimes: same period perturbations, when $\mu=0$; long-wavelength perturbations, when $0<\mu\ll1$ and finite wavelength perturbations, otherwise. Long-wavelength perturbations furnish the spectral information of $\mathcal{T}$ in the vicinity of the origin in $\mathbb{C}$; see \cite{BHJ2016}, for details. Hence, we say that $\eta$ is \emph{modulationally unstable} if the $L^2(\mathbb{T})$ spectra of $\mathcal{T}_{\mu, a}$ are not contained in the imaginary axis near the origin for $0<\mu\ll1$, and $\eta$ is modulationally stable otherwise.
\subsection{Unperturbed operators}\label{sec unper}
The spectral analysis of the operators $\mathcal{T}_{\mu, a}$ is based on perturbation arguments, where $\mathcal{T}_{\mu, a}$ is regarded as a perturbation of the constant-coefficient operator $\mathcal{T}_{\mu, 0}$. Indeed, the linear operator $\mathcal{T}_{\mu, 0}$ is given by
\begin{equation}\label{4.21}
\mathcal{T}_{\mu, 0}= k^4\left(\partial_z+i \mu\right)\left(1-\left(\partial_z+i \mu\right)^4\right),
\end{equation}
and the following estimate can be established straightforwardly
\begin{equation}\label{4.11}
\left\|\mathcal{T}_{\mu, a}-\mathcal{T}_{\mu, 0}\right\|_{H^5(\mathbb{T})\rightarrow L^2(\mathbb{T})}=O(|a|), \quad \text{as}\;a\rightarrow 0.
\end{equation}
A direct Fourier computation yields
\begin{equation}\label{4.31}
\mathcal{T}_{\mu, 0} \mathrm{e}^{i n z}=i \omega_{n,\mu} \mathrm{e}^{i n z}, \quad \text {with}\quad \omega_{n,\mu} =k^4(n+\mu)\left(1-(n+\mu)^4\right), \quad n \in \mathbb{Z}.
\end{equation}
In particular, the zero solution of \eqref{1.1} is spectrally stable with respect to square-integrable perturbations.
Furthermore, for small $|a|$, Lemma \ref{leb3.2} implies that multiple eigenvalues colliding on the imaginary axis may bifurcate from it, giving rise to instabilities, whereas simple eigenvalues remain purely imaginary. Hence, the precise locations of the eigenvalues $i\omega_{n,\mu}$ and, especially, their multiplicities need to be determined. The following lemma summarizes their collisions.
\begin{lemma}\label{lem4.1}
For $\mu\in[0,\frac 1 2]$, the collision occurs only  at $\omega_{0,0}=\omega_{-1,0}=\omega_{1,0}=0$.
\end{lemma}
\begin{proof}Observing that $f(x)=x-x^5$ is strictly decreasing on each of the intervals $(-\infty,-5^{-\frac{1}{4}})$ and $(5^{-\frac{1}{4}},+\infty)$ yields
\begin{equation}
\cdots > \omega_{-3,\mu} > \omega_{-2,\mu} > 0 > \omega_{1,\mu} > \omega_{2,\mu} > \omega_{3,\mu} > \cdots. \label{4.5}
\end{equation}
At $\mu=0$, it is obvious that $\omega_{-1,0}=\omega_{0,0}=\omega_{1,0}=0 $. For $\mu\in(0,\frac 1 2]$, we have
 \begin{itemize}
   \item $\omega_{-1, \mu}=k^4((\mu-1)-(\mu-1)^5)<0$ and $\omega_{0, \mu}=k^4\mu(1-\mu^4)>0$.
  \item $\omega_{-n, \mu}>0$, $n\geq 2$ and $\omega_{n, \mu}<0$, $n\geq 1$.
 \end{itemize}
Thus there are two types of possible collisions: of $i\omega_{0, \mu}$ and $i\omega_{-n, \mu}$, $n\geq 2$, and of $i\omega_{-1, \mu}$ and $i\omega_{n, \mu}$, $n\geq 1$. Due to
\begin{equation*}
\begin{aligned}
\omega_{-1, \mu}-\omega_{1, \mu} &= k^4(20\mu^2+10\mu^4) > 0,\\
\omega_{-2, \mu}-\omega_{0, \mu} &= k^4(30-80\mu+80\mu^2-40\mu^3+10\mu^4)=10k^4(\mu - 1)^2 (\mu^2 - 2\mu + 3) > 0
\end{aligned}
\end{equation*}
and \eqref{4.5}, we obtain
\[
\cdots>\omega_{-3, \mu}>\omega_{-2, \mu}>\omega_{0, \mu}>0>\omega_{-1, \mu}>\omega_{1,\mu}>\omega_{2, \mu}>\omega_{3, \mu}>\cdots.
\]
This shows that no collision happens for $\mu\in(0,\frac 1 2]$.
\end{proof}

In light of the above lemma, the only possible source of spectral instability is the collision at $\omega_{0,0}=\omega_{-1,0}=\omega_{1,0}=0$. We therefore focus on modulational (in)stability, i.e., we consider $i \omega_{n,\mu}$ for small $\mu$ near the origin in $\mathbb{C}$. If the modulational instability is ruled out for $\mu\ll 1$, the associated wave is necessarily spectrally stable.
%Since $\mathcal{T}_{\mu, 0}$ is Hamiltonian, the Krein signature from standard linear Hamiltonian theory can be used to detect possible collisions; details are given in \cite[Proposition 7.1.14]{Kapitula}. Specifically, the Krein signature $K_n$ of an eigenvalue $i\omega_{n, \mu}$ of $\mathcal{T}_{\mu, 0}$ is defined as
%\begin{equation}\label{4.41}
%K_n :=\operatorname{sgn}\left(\left\langle\mathcal{K}_{\mu, 0} \mathrm{e}^{i n z}, \mathrm{e}^{i n z}\right\rangle\right)
%=\operatorname{sgn}\left(1-\left(n+\mu\right)^4\right).
%\end{equation}
%A necessary condition for a pair of eigenvalues to bifurcate away from the imaginary axis upon collision is that they possess opposite Krein signatures. The Krein signatures are now considered in the following two cases.
 %\begin{itemize}
   %\item $\mu = 0$. In this case, all eigenvalues are found to possess negative Krein signatures, with the exception of the zero eigenvalue at $n=\pm1$, for which the Krein signature calculation is inconclusive. Consequently, the only scenario in which eigenvalues can leave the imaginary axis and become unstable is when $|\mu|$ is small and the collision takes place at the origin.
  %\item $\mu\neq 0$. It is straightforward to find that the eigenvalues $i\omega_{-1, \mu}$ and $i\omega_{0, \mu}$ have negative Krein signature, while all other eigenvalues have positive Krein signature. Thus, the eigenvalues among $i\omega_{n, \mu}$ that may lead to instability under perturbations are $i\omega_{-1, \mu}$ and $i\omega_{0, \mu}$.
 %\end{itemize}

\subsection{Modulational Instability Index}\label{sec spectra}
This subsection is devoted to the modulational instability of the wave $\eta$. We first locate the spectrum of $\mathcal{T}_{\mu, a}$ for sufficiently small $\mu>0$, $|a|$. Note that the operator $\mathcal{T}_{\mu, a}$ is a perturbation of $\mathcal{T}_{0, 0}$ satisfying $\left\|\mathcal{T}_{\mu, a}-\mathcal{T}_{0, 0}\right\|_{H^5(\mathbb{T})\rightarrow L^2(\mathbb{T})}=O(|a|+\mu)$
uniformly in the operator norm as $|a|$, $\mu\rightarrow 0$. A standard perturbation argument implies that the spectra of $\mathcal{T}_{\mu, a}$ and $\mathcal{T}_{0, 0}$ remain close for small $|a|$ and $\mu$. This together with Lemma \ref{lem4.1} yield the spectral splitting
\begin{equation*}
\sigma\left(\mathcal{T}_{\mu, a}\right) = \sigma_1\left(\mathcal{T}_{\mu, a}\right) \bigcup \sigma_2\left(\mathcal{T}_{\mu, a}\right), \quad \sigma_1\left(\mathcal{T}_{\mu, a}\right) \bigcap \sigma_2\left(\mathcal{T}_{\mu, a}\right)=\emptyset.
\end{equation*}
The set $\sigma_1\left(\mathcal{T}_{\mu, a}\right)$ consists of the three eigenvalues that, for small $|a|$, are the continuations of the eigenvalues $i\omega_{0, \mu}$, $i\omega_{ \pm 1, \mu}$ of $\mathcal{T}_{\mu, 0}$, while $\sigma_2\left(\mathcal{T}_{\mu, a}\right)$ comprises the continuations of the eigenvalues $i \omega_{n, \mu}$ with $|n| \geqslant 2$. Since, by Lemma \ref{lem4.1}, the set $\sigma_2\left(\mathcal{T}_{\mu, a}\right)$  lies on the imaginary axis, it suffices to determine the locations of the three eigenvalues in $\sigma_1\left(\mathcal{T}_{\mu, a}\right)$. The main result of this section is now stated as follows.
\begin{theorem}[Modulational Instability Index]\label{the5.1}
For $b\neq-1$, a sufficiently small, $2\pi/k$-periodic traveling wave
of \eqref{1.1} is modulationally unstable if
\begin{equation}\label{5.0}
\mathrm{In}(b):=4b^2-27b-6>0.
\end{equation}
While it is modulationally stable for $\mathrm{In}(b)<0$.
\end{theorem}
\begin{proof}The three eigenvalues contained in $\sigma_1\left(\mathcal{T}_{\mu, a}\right)$ are located by constructing a suitable basis $\left\{\phi_j(z ; \xi, a)\right\}_{j=1,2,3}$ for the associated spectral subspace and subsequently computing the resulting $3 \times 3$ matrix
\begin{equation}\label{5.2}
\mathbf{B}_{\mu, a} =\left(\frac{\left\langle\mathcal{T}_{\mu, a} \phi_j, \phi_l\right\rangle}{\left\langle\phi_j, \phi_j\right\rangle}\right)_{j, l=1,2,3},
\end{equation}
representing the action of $\mathcal{T}_{\mu,a}$ on this space and
\begin{equation}\label{5.3}
\mathbf{I}_a  =\left(\frac{\left\langle\phi_j, \phi_l\right\rangle}{\left\langle\phi_j, \phi_j\right\rangle}\right)_{j, l=1,2,3}.
\end{equation}
Then, for sufficiently small $\mu$ and $|a|$, perturbation theory implies that the eigenvalues of $\mathcal{T}_{\mu, a}$ coincide in location and multiplicity with the roots of the characteristic equation $\operatorname{det}\left(\mathbf{B}_{\mu, a}-\lambda \mathbf{I}_a\right)=0$.

First, for \(a = 0\) and $\mu$ sufficiently small, $1$ and $\mathrm{e}^{ \pm iz}$ form an orthogonal basis of the spectral subspace corresponding to the eigenvalues $i\omega_{0, \mu}$ and $i\omega_{\pm 1, \mu}$ of $\mathcal{T}_{\mu, 0}$. For our purposes, it is more convenient to work with a real basis
\begin{equation}\label{opera}
\phi_1(z ; \mu, 0)=\cos z, \quad \phi_2(z ; \mu, 0)=\sin z, \quad \phi_3(z ; \mu, 0)=1.
\end{equation}

Next, for $|a|$ sufficiently small but $\mu=0$, it is claimed that zero constitutes a generalized $L^2(\mathbb{T})$-eigenvalue of $\mathcal{T}_{0, a}$ with algebraic multiplicity three and geometric multiplicity two. Indeed, differentiating \eqref{2.21} with respect to $z$, $a$, $m$ and evaluating at $m = 0$, we find that
\begin{equation*}%\label{4.9}
\mathcal{T}_{0,a}\left(\partial_z \eta\right)=0, \;\; \mathcal{T}_{0,a}\left(\partial_a \eta\right)=-\left(\partial_a c\right)\left(\partial_z \eta\right), \;\; \mathcal{T}_{0,a}\left(\partial_m \eta\right)=-\left(\partial_m c\right)\left(\partial_z \eta\right),
\end{equation*}
respectively. Using expansions of $\eta$ and $c$ from \eqref{2.101} and \eqref{2.111} respectively, we construct a basis compatible with the one obtained at $a=0$ for $b\neq-1$ as follows
\begin{align}
\phi_1(z ; 0, a) :&=  -\frac{1}{4(b+1)k^6}\left(\left(\partial_m c\right)\left(\partial_a \eta\right)-\left(\partial_a c\right)\left(\partial_m \eta\right)\right)(z ; k, a, 0) \nonumber\\
&=  \cos z-\frac{(2b-3)^2}{15(b+1)k^2}a+\frac{8b+3}{15k^2}a \cos 2 z+O\left(a^2\right), \label{1}\\
\phi_2(z ; 0, a):&=  -\frac{1}{a} \partial_z \eta(z ; k, a, 0)=\sin z+\frac{8b+3}{15k^2}a\sin 2 z+O\left(a^2\right),\label{2}\\
\phi_3(z ; 0, a):&=  \frac{1}{k^4} \partial_m \eta(z ; k, a, 0)=1+O\left(a^2\right).\label{3}
\end{align}

To summarize, in the case $a=0$ with $\mu$ sufficiently small, the operator $\mathcal{T}_{\mu, 0}$ admits three purely imaginary eigenvalues near the origin, and the functions in \eqref{opera} form an orthogonal basis of the associated spectral subspace. In the case $\mu=0$ and $|a|$ sufficiently small, the operator $\mathcal{T}_{0, a}$ possesses three eigenvalues at the origin, and the functions in \eqref{1}-\eqref{3} form a basis of the corresponding eigenspace. By spectral perturbation theory, the functions $\phi_j(\cdot ; 0, a)$ can be extended into a $\mu$-dependent basis of the spectral subspace for $0<|a|$, $\mu \ll 1$. However, as argued in \cite{HUR,Johnson2}, the variations of the basis functions $\phi_j(\cdot ; \mu, a)$ do not affect the asymptotic calculations presented below, since they contribute only to higher-order terms that are not needed here. Consequently, in what follows, all calculations are performed using the $\mu$-independent basis $\phi_j(\cdot ; 0, a)$.

For sufficiently small $|a|$ and $\mu$, a Baker-Campbell-Hausdorff expansion yields that
\begin{equation}\label{Aexp}
\mathcal{T}_{\mu, a}=T_{0, a}+i \mu T_{1, a}-\frac{1}{2} \mu^2 T_{2, a}+O\left(\mu^3\right),
\end{equation}
as $\mu\rightarrow 0$, where
\begin{align}
T_{0, a} &=\mathcal{T}_{0, a}=T_0-4a(b+1)k^2\p_z^3\cos z-10ak^2\left(\cos z\p_z+\sin z\p_z^2\right)+O\left(a^2\right),\label{0exp}\\
T_{1, a}&:=\left[\mathcal{T}_{0, a}, z\right]=\left[T_0, z\right]-12a(b+1)k^2\p_z^2\cos z-10ak^2\cos z-20ak^2\sin z\p_z+O\left(a^2\right),\label{A1a}\\
T_{2, a}&:=\left[T_{1, a}, z\right]=\left[\left[T_0, z\right], z\right]+O(a), \label{A2a}
\end{align}
with
\begin{equation}\label{TL0}
T_{0} = \mathcal{T}_{0, 0} = c_0 \partial_z - k^4 \partial_z^5,\quad
T_{1} := [T_0, z] = c_0 - 5k^4 \partial_z^4,\quad
T_{2} := \bigl[[T_0, z], z\bigr] = -20k^4 \partial_z^3.
\end{equation}
Note that \( T_{1} \) and \( T_{2} \) are well defined in the periodic setting even though $z$ is not. Applying the operator  $\mathcal{T}_{\mu, a}$ in \eqref{Aexp} to the basis functions $\phi_j$ given in \eqref{1}-\eqref{3}, and then taking the
$L^2(\mathbb{T})$-inner product of the resulting expressions against the same basis functions, and finally truncating the expansion at order $O(\mu^3 + \mu^2 a + a^2)$, we obtain
\begin{align*}
\left\langle\mathcal{T}_{\mu, a} \phi_1, \phi_1\right\rangle & =\left\langle-4i\mu k^4 \cos z+\frac{-4b^2+87b+66}{15(b+1)}i\mu a k^2\right.\\
&\quad \left.-\frac{34(8b+3)}{15}i \mu a k^2 \cos 2z+10\mu^2 k^4 \sin z, \cos z-\frac{(2b-3)^2}{15(b+1)k^2}a+\frac{8b+3}{15k^2}a \cos 2 z\right\rangle\\
&=-2i \mu k^4, \\
\left\langle\mathcal{T}_{\mu, a} \phi_1, \phi_2\right\rangle & =\left\langle-4i\mu k^4 \cos z+\frac{-4b^2+87b+66}{15(b+1)}i\mu a k^2\right.\\
&\quad \left.-\frac{34(8b+3)}{15}i \mu a k^2 \cos 2z+10\mu^2 k^4 \sin z, \sin z+\frac{8b+3}{15k^2}a\sin 2 z\right\rangle\\
& =5\mu^2 k^4, \\
\left\langle\mathcal{T}_{\mu, a} \phi_1, \phi_3\right\rangle & =\left\langle-4i\mu k^4 \cos z+\frac{-4b^2+87b+66}{15(b+1)}i\mu a k^2-\frac{34(8b+3)}{15}i \mu a k^2 \cos 2z+10\mu^2 k^4 \sin z, 1\right\rangle\\
&=\frac{-4b^2+87b+66}{15(b+1)}i\mu a k^2,\\
\left\langle\mathcal{T}_{\mu, a} \phi_2, \phi_1\right\rangle & =\left\langle-4i\mu k^4 \sin z-\frac{34(8b+3)}{15}i \mu ak^2 \sin 2z\right.\\
&\quad \left.-10 \mu^2 k^4 \cos z, \cos z-\frac{(2b-3)^2}{15(b+1)k^2}a+\frac{8b+3}{15k^2}a \cos 2 z\right\rangle\\
& =-5\mu^2 k^4, \\
\left\langle\mathcal{T}_{\mu, a} \phi_2, \phi_2\right\rangle & =\left\langle-4i\mu k^4 \sin z-\frac{34(8b+3)}{15}i \mu ak^2 \sin 2z-10 \mu^2 k^4 \cos z, \sin z+\frac{8b+3}{15k^2}a\sin 2 z\right\rangle\\
& =-2i \mu k^4, \\
\left\langle\mathcal{T}_{\mu, a} \phi_2, \phi_3\right\rangle & =0,\\
\left\langle\mathcal{T}_{\mu, a} \phi_3, \phi_1\right\rangle& =\left\langle-4a(b+1)k^2\sin z+i\mu k^4\right.\\
&\quad \left.+2a(6b+1) i\mu k^2 \cos z,\cos z-\frac{(2b-3)^2}{15(b+1)k^2}a+\frac{8b+3}{15k^2}a \cos 2 z\right\rangle\\
&=\frac{86b^2+117b+6}{15(b+1)}i \mu a k^2,\\
\left\langle\mathcal{T}_{\mu, a} \phi_3, \phi_2\right\rangle& =\left\langle-4a(b+1)k^2\sin z+i\mu k^4+2a(6b+1) i\mu k^2 \cos z, \sin z+\frac{8b+3}{15k^2}a \sin 2 z\right\rangle\\
&=-2a(b+1) k^2,\\
\left\langle\mathcal{T}_{\mu, a} \phi_3, \phi_3\right\rangle&=\left\langle-4a(b+1)k^2\sin z+i\mu k^4+2a(6b+1) i\mu k^2 \cos z, 1\right\rangle\\
&=i\mu k^4.
\end{align*}
with $\mu,|a|\rightarrow 0$. Moreover, a direct computation gives
$$
\begin{aligned}
\left\langle\phi_1, \phi_1\right\rangle & =\left\langle\phi_2, \phi_2\right\rangle=\frac{1}{2}+O\left(a^2\right), \quad
\left\langle\phi_1, \phi_2\right\rangle =\left\langle\phi_2, \phi_1\right\rangle=\left\langle\phi_2, \phi_3\right\rangle  =\left\langle\phi_3, \phi_2\right\rangle =0+O\left(a^2\right), \\
\left\langle\phi_1, \phi_3\right\rangle & =\left\langle\phi_3, \phi_1\right\rangle=-\frac{(2b-3)^2}{15(b+1)k^2}a+O\left(a^2\right), \quad
\left\langle\phi_3, \phi_3\right\rangle  =1+O\left(a^2\right)
\end{aligned}
$$
as $ |a|\rightarrow 0$. To summarize, \eqref{5.2} and \eqref{5.3} become
\begin{equation}\label{Ba}
\begin{aligned}
\mathbf{B}_{\mu, a}
&= \begin{pmatrix}
-4i\mu k^4 & 10\mu^2 k^4 & \frac{-8b^2+174b+132}{15(b+1)}i\mu a k^2 \\
-10\mu^2 k^4 & -4i\mu k^4 & 0 \\
\frac{86b^2+117b+6}{15(b+1)}i\mu a k^2 & -2a(b+1)k^2 & i\mu k^4
\end{pmatrix} + O(\mu^3+\mu^2a+a^2) \\
&= ak^2 \begin{pmatrix}
0 & 0 & 0 \\
0 & 0 & 0 \\
0 & -2(b+1) & 0
\end{pmatrix} + i\mu k^4 \begin{pmatrix}
-4 & 0 & 0 \\
0 & -4 & 0 \\
0 & 0 & 1
\end{pmatrix} \\
&+ i\mu a k^2 \begin{pmatrix}
0 & 0 & \frac{-8b^2+174b+132}{15(b+1)} \\
0 & 0 & 0 \\
\frac{86b^2+117b+6}{15(b+1)} & 0 & 0
\end{pmatrix} + \mu^2 k^4 \begin{pmatrix}
0 & 10 & 0 \\
-10 & 0 & 0 \\
0 & 0 & 0
\end{pmatrix} + O(\mu^3+\mu^2a+a^2)
\end{aligned}
\end{equation}
and
\begin{equation}\label{Ia}
\mathbf{I}_a=\left(\begin{array}{ccc}
1 & 0 & -\frac{2(2b-3)^2}{15(b+1)k^2}a \\
0 & 1 & 0 \\
-\frac{(2b-3)^2}{15(b+1)k^2}a & 0 & 1
\end{array}\right)+O\left(a^2\right)
=\mathbf{I}-\frac{(2b-3)^2}{15(b+1)k^2}a\left(\begin{array}{lll}
0 & 0 & 2 \\
0 & 0 & 0 \\
1 & 0 & 0
\end{array}\right)+O\left(a^2\right)
\end{equation}
as $\mu,|a|\rightarrow 0$. Here $\mathbf{I}$ represents the $3 \times 3$ identity matrix.

We now turn to the roots of the characteristic polynomial
$$
\operatorname{det}\left(\mathbf{B}_{\mu, a}-\lambda \mathbf{I}_a\right)=D_3(\mu, a) \lambda^3+i D_2(\mu, a) \lambda^2+D_1(\mu, a) \lambda+i D_0(\mu, a)
$$
for sufficiently small $\mu$, $|a|$, where $\mathbf{B}_{\mu, a}$ and $\mathbf{I}_a$ are defined in \eqref{Ba} and \eqref{Ia}, respectively. Detailed discussions are available in \cite[Section 3.3]{HUR} and \cite[Proposition 5.1]{HARAGUS}. Here we only outline the essential points.

Observe that for $\mu>0$ and $\mu\rightarrow0$, we have $D_j=\mu^{3-j} d_j$, $j=0, 1, 2, 3$. Consequently, we may write that
$$
\operatorname{det}\left(\mathbf{B}_{\mu, a}-(-i \mu) \lambda \mathbf{I}_a\right) = i \mu^3\left(d_3(\mu, a) \lambda^3-d_2(\mu, a) \lambda^2-d_1(\mu, a) \lambda+d_0(\mu, a)\right),
$$
where \(d_0, d_1, d_2, d_3\) are real-valued and depend analytically on \(\mu\), \(a\) for any \(\mu > 0\) and \(|a|\) sufficiently small. A periodic traveling wave $\eta(z; k, a, 0)$ of \eqref{1.1} is said to be modulationally unstable if the determinant $\operatorname{det}\left(\mathbf{B}_{\mu, a}-(-i \mu) \lambda \mathbf{I}_a\right)$ admits a pair of complex conjugate roots. Equivalently,
\[
\Delta_{\mu, a}:= 18 d_3 d_2 d_1 d_0+d_2^2 d_1^2
 +4 d_2^3 d_0+4 d_3 d_1^3-27 d_3^2 d_0^2<0
\]
for $\mu>0$ and sufficiently small $\mu$, $|a|$, and the wave is modulationally stable when $\Delta_{\mu, a}>0$. Since $\Delta_{\mu, a}$ is even in both $\mu$ and $a$, it follows that
\[
\Delta_{\mu, a}:= \Delta_{\mu, 0}
 +\Lambda(k,b)a^2+O\left(a^2\left(a^2+\mu^2\right)\right)
\]
as $ a \rightarrow 0$ for $\mu>0$ sufficiently small. By means of \eqref{Ba} and \eqref{Ia}, a Mathematica calculation reveals that
$$
\Delta_{\mu, 0}=250000k^{24}\mu^2(1-4\mu^2)^2>0,\qquad \Lambda(k,b)=-\frac{20000}{3}k^{20}\mathrm{In}(b),
$$
where $\mathrm{In}(b)$ is defined in \eqref{5.0}. Then the underlying wave is modulationally unstable if $\mathrm{In}(b)>0$, or equivalently, $\Lambda(k,b)<0$. In fact, if \( \Lambda(k,b)<0\), then \(\Delta_{\mu, a} < 0\) for \(\mu > 0\) and sufficiently small, depending on fixed \( |a| \) sufficiently small, implying modulational instability, whereas if \( \Lambda(k,b)> 0\), then \(\Delta_{\mu, a} > 0\) for \(\mu > 0\) and \( \mu, |a|\) sufficiently small, implying modulational stability. This completes the proof of Theorem \ref{the5.1}.
\end{proof}

\begin{remark}\label{rem5.2}
A straightforward analysis of the quadratic polynomial $\mathrm{In}(b)$ from Theorem \ref{the5.1} shows that $\mathrm{In}(b)<0$ if and only if $b\in\left(\alpha,\,\beta\right)$, and $\mathrm{In}(b)>0$ for all other real $b\neq 1$, where $\alpha=\frac{27-5\sqrt{33}}{8}\approx -0.215$ and $\beta=\frac{27+5\sqrt{33}}{8}\approx 6.965$. We then conclude from Theorem \ref{the5.1} that the only integrable models in \eqref{1.1}, namely the Sawada-Kotera (SK) equation ($b=1/4$), the Kaup-Kupershmidt (KK) equation ($b=4$), and the Lax equation ($b=3/2$), do not exhibit the modulational instability, and hence do not suffer from spectral instability either (see the discussion below Lemma \ref{lem4.1}). These findings are consistent with the spectral stability established for SK, KK, and Lax solitary waves in the limit $k\rightarrow 0$ (see \cite{WZ0}, \cite{WZ} and \cite{Pe}, respectively).
\end{remark}

\vspace{0.5cm}
\noindent {\bf Acknowledgements}
LLF was partially supported by Tianyuan Fund for Mathematics of the National Natural Science Foundation of China (Grant No. 12426607) and the Natural Science Foundation of Henan Province of China (Grant No. 252300421218).

\vspace{0.5cm}
\noindent {\bf Conflict of interest}
The authors declare that there is no conflict of interest.

\vspace{0.5cm}
\noindent {\bf Data Availability}
There is no data associated to this work.

\bibliographystyle{siam}

%\addtocontents{toc}{\setcounter{tocdepth}{1}}
%\bibliographystyle{siam}
%\bibliography{Reference}
\end{document}